\pdfoutput=1
\documentclass[10pt,leqno]{amsart}
\usepackage[letterpaper,textwidth=5.6in,textheight=8.4in,centering]{geometry}
\usepackage{amssymb,mathtools}
\usepackage{xurl}
\usepackage[hidelinks]{hyperref}
\numberwithin{equation}{section}
\newtheorem{theorem}{Theorem}[section]
\newtheorem{lemma}[theorem]{Lemma}
\newtheorem{proposition}[theorem]{Proposition}

\theoremstyle{definition}

\theoremstyle{remark}
\newtheorem{remark}[theorem]{Remark}

\allowdisplaybreaks[2]
\newcommand{\R}{\mathbb R}
\newcommand{\B}{\mathcal B}
\newcommand{\A}{\mathcal A}
\newcommand{\curl}{\operatorname{curl}}
\newcommand{\eps}{\varepsilon}
\newcommand{\supp}{\operatorname{supp}}
\newcommand{\id}{\mathrm{Id}}

\input{glyphtounicode}\pdfgentounicode=1

\newcommand{\Tr}{\operatorname{Tr}}

\newcommand{\EE}{\mathcal E}
\newcommand{\Div}{\operatorname{div}}
\newcommand{\Dt}{\partial_t-\nu\Delta}
\newcommand{\Vn}[1]{\|#1\|_V}
\newcommand{\cc}{C_c^\infty}
\title[Optimal numbers of actuators and outputs]{Optimal numbers of actuators and outputs for semiglobal stabilization of the three-dimensional Navier--Stokes equations}
\author[F. Huang \and J. Huang \and Z. Liu \and Y. Zhuo]{Feizheng Huang \and Jiarui Huang \and Zhaobo Liu\textsuperscript{*} \and Yuesheng Zhuo}
\thanks{Institute for Advanced Study, Shenzhen University, Shenzhen, China.
\textsuperscript{*}Corresponding author. Emails:
\href{mailto:1755064921@qq.com}{1755064921@qq.com} (F.~Huang),
\href{mailto:2024640032@mails.szu.edu.cn}{2024640032@mails.szu.edu.cn} (J.~Huang),
\href{mailto:liuzhaobo@szu.edu.cn}{liuzhaobo@szu.edu.cn} (Z.~Liu),
\href{mailto:yorzenn@gmail.com}{yorzenn@gmail.com} (Y.~Zhuo).}
\hypersetup{pdftitle={Optimal numbers of actuators and outputs for semiglobal stabilization of the three-dimensional Navier-Stokes equations},
  pdfauthor={Feizheng Huang, Jiarui Huang, Zhaobo Liu, Yuesheng Zhuo}}
\begin{document}
\begin{abstract}
We study semiglobal exponential stabilization at rest for the three-dimensional Navier--Stokes equations in a smooth bounded domain with no-slip boundary conditions.
For a prescribed decay rate $\lambda>0$, let $d_\lambda$ be the largest multiplicity of an eigenvalue of the viscous Stokes operator strictly below $\lambda$.
We prove that, whenever $d_\lambda\ge2$, the minimum numbers of actuators and scalar outputs are the same for local and semiglobal stabilization.
Both equal $d_\lambda$.
The lower bounds hold for finite-dimensional Lipschitz controllers with outputs differentiable at rest.
A single choice of actuator profiles and output map attains both minima simultaneously on every ball of solenoidal initial data in $H^1_0$ centered at zero.
The control and observation regions may be arbitrarily small and disjoint.
It suffices to modify one linear observation by a smooth function that vanishes to all orders at rest and can be arbitrarily small in any prescribed $C_b^r$ norm.
Using only linear observations, we also establish semiglobal exponential tracking of smooth time-dependent solutions satisfying uniform regularity bounds.
In this case, the numbers of actuators and outputs may depend on the bound on the initial tracking error.
\end{abstract}
\maketitle

\section{Introduction}

How many actuators and scalar outputs are needed to stabilize a fluid at a prescribed exponential rate?
Consider the three-dimensional Navier--Stokes equations in a ball with the no-slip boundary condition.
Let the prescribed decay rate be the second distinct eigenvalue of the viscous Stokes operator.
We prove that three actuators and three scalar outputs are necessary and sufficient within the class of feedback laws specified below.
A slight increase in the rate raises both minima to eight (Remark~\ref{rem:ball}).
Neither minimum increases with the size of the initial data.

We consider finite-dimensional Lipschitz controllers of the form~\eqref{law} with output maps Fr\'echet differentiable at zero.
Even for local stabilization, the largest multiplicity of an eigenvalue of the viscous Stokes operator strictly below the prescribed rate is a lower bound on both numbers.
On any smooth bounded connected domain in three dimensions, we attain both bounds simultaneously for arbitrarily large initial data if this multiplicity is at least two.
The actuator profiles and output map are fixed independently of the bound on the $H^1_0$ norm of the initial velocity.
The feedback law and memory dimension may depend on this bound.

Let $\Omega\subset\R^3$ be a smooth bounded connected domain with boundary $\Sigma$ and outward unit normal $n$.
The control and observation regions $\omega_c,\omega_o$ are nonempty open subsets of $\Omega$ and may be arbitrarily small and disjoint.
For viscosity $\nu>0$, the velocity $u$ and pressure $\pi$ satisfy
\begin{equation}\label{eq:ns}
 \begin{cases}
  \partial_t u-\nu\Delta u+(u\cdot\nabla)u+\nabla\pi=g,\qquad \Div u=0 & \text{in }(0,\infty)\times\Omega,\\
  u=0\quad\text{on }(0,\infty)\times\Sigma,\qquad u(0,\cdot)=u_0 & \text{in }\Omega,
 \end{cases}
\end{equation}
where the controller uses measurements in $\omega_o$ to determine the force $g$ supported in $\omega_c$.

\subsection{Main results}
We use the spaces
\[
 H=\{u\in L^2(\Omega)^3:\Div u=0,\ u\cdot n=0\text{ on }\Sigma\},
 \qquad V=H\cap H^1_0(\Omega)^3,\qquad \Vn u=\|\nabla u\|_2.
\]
Here the normal trace in $H$ is understood in the weak sense. We extend smooth compactly supported functions by zero.
We write $\Tr$ for the boundary trace, $\|\cdot\|_p$ for the spatial $L^p$ norm and $(u,v)=\int_\Omega u\cdot v\,dx$.
Let $P:L^2(\Omega)^3\to H$ be the Leray projection and $A=-P\Delta$ the Stokes operator with domain $H^2(\Omega)^3\cap V$.
By a global strong solution of~\eqref{eq:ns} we mean a solution of the projected equation in
\[
 C([0,\infty);V)\cap L^2_{\mathrm{loc}}([0,\infty);H^2(\Omega)^3)\cap H^1_{\mathrm{loc}}([0,\infty);H).
\]
The pressure gradient is recovered by applying $I-P$.

For a prescribed rate $\lambda>0$, we call the eigenvalues $a<\lambda$ of $\nu A$ \emph{slow}. Set
\begin{equation}\label{eq:slow-spaces}
 E_a=\ker(\nu A-aI)\quad(a>0),\qquad d_\lambda=\max_{a<\lambda}\dim E_a ,
\end{equation}
with $\max\varnothing=0$. Spectral sums and maxima run over distinct eigenvalues of $\nu A$.
A mode with $a=\lambda$ already decays as $e^{-\lambda t}$ under the free Stokes evolution.

We use $m$ fixed actuator profiles $b_i\in\cc(\omega_c)^3$ and $p$ scalar outputs given by a map $Y:L^2(\omega_o)^3\to\R^p$.
Put $Bc=\sum_{i=1}^m c_i b_i$ for $c\in\R^m$. The controller has memory $z$ and satisfies
\begin{equation}\label{law}
 y=Y(u|_{\omega_o}),\qquad \dot z=F(t,z,y),\qquad z(0)=0,\qquad
 g=BG(t,z,y),\qquad (z,y)\in\R^n\times\R^p,
\end{equation}
where $F$ and $G$ are smooth in time and globally Lipschitz in $(z,y)$ uniformly in $t\ge0$.
We suppress the restriction to $\omega_o$ in $Y(u)$ and $DY(0)u$.

For $\Vn{u_0}\le R$ we seek a uniform estimate
\begin{equation}\label{decay}
 \Vn{u(t)}\le M_R e^{-\lambda t}\Vn{u_0}\qquad(t\ge0).
\end{equation}

\begin{theorem}\label{sharp}
Fix $\lambda>0$ with $d=d_\lambda\ge2$. Among controllers of the form~\eqref{law} with $Y$ Fr\'echet differentiable at zero, the minimum numbers of actuators and scalar outputs required for exponential stabilization at rate $\lambda$ are both $d$.

\smallskip
\noindent\textup{(i)} If for some $R,M_R>0$ every $u_0\in V$ with $\Vn{u_0}\le R$ admits a global strong solution of~\eqref{eq:ns} and~\eqref{law} satisfying~\eqref{decay}, then $m\ge d$ and $p\ge d$.

\smallskip
\noindent\textup{(ii)} One choice of actuator profiles and output map attains both bounds simultaneously for all $R>0$.

We call a smooth function $\Psi:L^2(\omega_o)^3\to\R$ \emph{flat at zero} if $\Psi(0)=0$ and all its Fr\'echet derivatives vanish there.
We denote by $\|\Psi\|_{C_b^r}$ the supremum of $\|D^j\Psi(w)\|$ over $w\in L^2(\omega_o)^3$ and $0\le j\le r$, with $D^0\Psi=\Psi$.

More precisely, fix $\mathcal C=(\mathcal C_j)_{j=1}^d$, $\mathcal C_j u=(u,\phi_j)$, with $\phi_j\in\cc(\omega_o)^3$ such that
\[
 \ker\mathcal C\cap E_a=\{0\}\qquad(a<\lambda).
\]
For every integer $r\ge0$ and every $\delta>0$, one can choose solenoidal profiles $b_1,\dots,b_d\in\cc(\omega_c)^3$ and outputs
\[
 Y_1(u)=\mathcal C_1u+\Psi(u|_{\omega_o}),\qquad Y_j(u)=\mathcal C_ju\quad(2\le j\le d),
\]
where $\Psi$ is smooth, globally Lipschitz and flat at zero, with $\|\Psi\|_{C_b^r}<\delta$.
For each $R>0$, one can then choose an integer $n\ge1$, feedback maps $F,G$ and a constant $M_R>0$ with the following property.
For every $u_0\in V$ with $\Vn{u_0}\le R$, the coupled system~\eqref{eq:ns} and~\eqref{law} admits a unique global strong solution satisfying~\eqref{decay}.
\end{theorem}

Allowing $m$ and $p$ to depend on $R$, we can track a time-dependent flow using only linear observations.
Let $\bar u$ be a known global smooth solution of~\eqref{eq:ns} with the same no-slip boundary condition and a smooth force $f_0$ in place of $g$. We assume that
\begin{equation}\label{background}
 \sup_{t\ge0}\big(\|\bar u(t)\|_{C^2(\overline\Omega)}
 +\|\partial_t\bar u(t)\|_{C^1(\overline\Omega)}\big)<\infty .
\end{equation}
Write $N(v,w)=(v\cdot\nabla)w$. Under the force $f_0+g$, the error $v=u-\bar u$ satisfies
\begin{equation}\label{error}
 v_t+\nu Av+P\{N(v,v)+N(\bar u,v)+N(v,\bar u)\}=Pg,\qquad v(0)=v_0=u_0-\bar u(0).
\end{equation}

\begin{theorem}\label{tracking}
For every $R,\lambda>0$, there exist integers $m,p,n\ge1$, a constant $M_R>0$ and a controller~\eqref{law} for $v$ with linear observations
\[
 Y_j(v)=(v,\phi_j),\qquad \phi_j\in\cc(\omega_o)^3,\qquad 1\le j\le p,
\]
such that the following holds.
For every $v_0\in V$ with $\Vn{v_0}\le R$, the system~\eqref{error} and~\eqref{law} has a unique global strong solution satisfying
\[
 \Vn{u(t)-\bar u(t)}\le M_R e^{-\lambda t}\Vn{u_0-\bar u(0)}\qquad(t\ge0).
\]
\end{theorem}

\begin{remark}\label{rem:ball}
Let $\Omega\subset\R^3$ be a ball and let $a_1<a_2$ be the first two distinct eigenvalues of $\nu A$.
On the unit ball the first two frequencies are the first positive zeros of the spherical Bessel functions $j_1,j_2$. The eigenvalues of $\nu A$ on a ball of radius $s$ are the squared frequencies scaled by $\nu/s^2$. The first eigenspace has dimension three~\cite{hmp}. At the second frequency the angular decomposition gives five toroidal modes of degree two and three poloidal modes of degree one, exhausting $E_{a_2}$ by~\cite[Theorem~3]{rummler} and the ordering of the zeros.
With the observations constructed in Section~\ref{act}, the strict cutoff $a<\lambda$ in~\eqref{eq:slow-spaces} and Theorem~\ref{sharp} show that both minima rise from $3$ at $\lambda=a_2$ to $8$ at $\lambda=a_2+\eps$ for all sufficiently small $\eps>0$.
\end{remark}

\begin{remark}
Our construction uses countably many localized tests in $\Psi$, and whether the linear observations $\mathcal C$ alone suffice in Theorem~\ref{sharp} remains open.
By~\eqref{decay}, zero initial data give zero velocity and projected control. Thus stabilization for every radius with $Y=\mathcal C$ would in particular imply that every strong solution of~\eqref{eq:ns} with $g=0$ on its maximal interval $[0,T_{\max})$ satisfies
\[
 T_{\max}<\infty\quad\Longrightarrow\quad \mathcal Cu\not\equiv0\ \text{on }(0,T_{\max}).
\]
\end{remark}

\subsection{Related work}
Badra and Takahashi~\cite{bt,ft} showed that, under the hypotheses of~\cite[Theorem~1.6]{ft}, the minimum number of control directions equals the largest geometric multiplicity among the eigenvalues to be stabilized, provided the Fattorini criterion holds for these eigenvalues.
For $-\nu A$, their maximum runs over $a\le\lambda$ since they require decay strictly faster than $e^{-\lambda t}$~\cite[(1.12) and Theorem~1.6]{ft}.
To achieve~\eqref{decay}, we need only consider $a<\lambda$ in~\eqref{eq:slow-spaces}.

Local stabilization of the Navier--Stokes equations by finite-dimensional interior feedback is known near stationary solutions~\cite{btri,lpt} and near nonstationary solutions in three dimensions~\cite{brs}.
See also~\cite{rt,rbd} for boundary feedback and~\cite{xiang} for local stabilization in small time in two dimensions.
For semiglobal stabilization of semilinear parabolic equations, Rodrigues~\cite{rsemi} chooses the number of actuators according to the size of the initial data.
In Theorem~\ref{sharp} the profiles and output maps are independent of this size.

To treat large data we draw on global controllability.
We refer to~\cite{cms,lsz} for Navier slip conditions and to~\cite{cmsz} for a rectangle with no-slip conditions on two sides and a small additional distributed force.

Under the no-slip condition, we proved in~\cite{hlz} that in two and three dimensions a smooth force supported in an arbitrarily small interior ball can join any two free Leray--Hopf trajectories within any prescribed time interval of positive length.
In three dimensions, Coron and Lissy~\cite{cl} proved local null controllability with a single control component.
In~\cite[Theorem~2]{hlz} we used a force in any prescribed direction to obtain global approximate controllability in $H$ and, for initial data in $V$, global null controllability by strong solutions.

In a remarkable advance, Liao, L\"u, Wang and Zhang~\cite[Theorems~1.1 and~1.3]{llwz} established global exact controllability to arbitrary free Leray--Hopf trajectories with a single scalar control in both two and three dimensions.
Their interior force can be chosen smooth, supported in any prescribed nonempty open subset and parallel to any prescribed direction.
They also proved that prescribing only the normal velocity on an arbitrary nonempty open part of the boundary suffices to reach the target without a body force.
In both cases the controlled solution agrees with the target from any prescribed positive time onwards.

Compare a force acting in a fixed direction $e$ with one generated by $m$ fixed actuator profiles.
\[
 g(t,x)=e\,\zeta(t,x)\qquad\text{versus}\qquad
 g(t,x)=\sum_{i=1}^m G_i(t,z(t),y(t))b_i(x).
\]
In the first case, the scalar amplitude $\zeta$ may vary in both time and space. In the second, only the coefficients of the prescribed spatial profiles vary with time.

We use the quadratic nonlinearity to generate further directions, as in the saturation method of Agrachev and Sarychev~\cite{as,as2} and its developments in three dimensions~\cite{phan,sh,shp}.
Buffe, Duca and Parada~\cite{bdp} proved global approximate controllability on tori with finitely many localized forces.
Here the same profiles must also satisfy the rank conditions on every slow eigenspace.

Determining modes~\cite{fp} and continuous data assimilation~\cite{aot,bbj} address the recovery of a flow from partial measurements.
See also~\cite{rod} for parabolic observers and~\cite{bhw} for numerical output feedback for incompressible flows.
Our use of a scalar output over a short time interval is related to determining functionals~\cite{kkz} and delay embeddings~\cite{rob}.

We first make the error small in $V$ and then apply local feedback. For tracking, all local linear observations on a short interval determine the endpoint by unique continuation and forward uniqueness. For stabilization at rest, a single flat perturbation ensures that the history of $Y_1$ determines the endpoint of the free evolution for every $R$.

In Section~\ref{returns} we adapt the transport and boundary layer constructions of~\cite{hlz} to select an auxiliary force that depends continuously on the velocity error at the end of the free evolution.
For each $R$, compactness allows us to approximate this force uniformly in $L^2$ over the family of free histories using finitely many weighted integrals of the observations.
In Theorem~\ref{sharp}, we then use the quadratic nonlinearity to approximate the effect of these forces on the terminal velocity with the same $d_\lambda$ actuators used for local stabilization.
\section{Continuous selection of local controls}\label{returns}
We first construct an auxiliary force that depends continuously on the velocity error at the end of a short interval of free evolution.
Write $(Dw)_{ij}=\partial_j w_i$. Unless fixed explicitly, $C$ denotes a positive constant that may change from line to line. Subscripts indicate additional dependencies. Set $\EE(I)=C(\overline I;H^1(\Omega)^3)\cap H^1(I;L^2(\Omega)^3)\cap L^2(I;H^2(\Omega)^3)$ and $\EE_0(I)=\EE(I)\cap C(\overline I;V)$ with sum norms. Strong solutions of~\eqref{error} lie locally in $\EE_0$. Segments with $g=0$ are \emph{free}.
We use smooth dependence on data and $L^2$ forces, smoothing, and continuation under an $L^4$ bound~\cite[Appendix~A.1]{hlz}.
Choose $0<T\le1$ so that free solutions for $\Vn{v_0}\le R$ exist on $[0,T]$. Set $t_R=T/4$. On $[0,T]$ we have $\|v\|_{\EE_0((0,T))}\le C_R\Vn{v_0}$. Let $\mathcal H$ be the free histories on $[t_R/2,t_R]$, indexed by their states at $t_R/2$. Weak compactness and Rellich's theorem make the initial ball compact in $L^4$. Evolution to positive time is continuous from $L^4$ to $V$, so the states at $t_R/2$ form a compact set in $V$. The same holds for $\mathcal H$ in $C_tV$ by continuous dependence. Smoothing bounds all derivatives uniformly.

\begin{lemma}\label{lem:selection}
Fix a ball $B_0\Subset\omega_c$ and $\eta>0$.
For arbitrarily small $\tau>0$, one can choose forces $g_x\in\cc((0,\tau)\times B_0)^3$ for $x\in\{h(t_R):h\in\mathcal H\}\subset V$ so that $x\mapsto g_x$ is continuous into $L^2((0,\tau)\times B_0)^3$ and vanishes near $x=0$. With time measured from $t_R$, the strong solution of~\eqref{error} with $v(0)=x$ and $g=g_x$ exists on $[0,\tau]$ and satisfies $\sup_x\|v(\tau)\|_4<\eta$.
\end{lemma}

\begin{proof}
\emph{Step 1 (Return flow).}
By density and compactness, cover $\{h(t_R):h\in\mathcal H\}$ by finitely many balls in $V$ of radius $\eta/[8(1+\|V\hookrightarrow L^4\|)]$ centered at solenoidal fields $c_i\in\cc(\Omega)^3$. By best approximation, the $V$-orthogonal projection $Q$ onto their span satisfies $\sup_x\|x-Qx\|_4<\eta/8$. For a smooth $\chi\colon[0,\infty)\to[0,1]$ equal to zero up to $\eta/4$ and one from $\eta/2$ onwards, set
\begin{equation}\label{eq:cutoffs}
 c_x=-\chi(\|x\|_4)Qx,\qquad s=\chi(2\|x\|_4),\qquad \sup_x\|x+c_x\|_4<5\eta/8 .
\end{equation}
Indeed $x+c_x=(1-\chi)x+\chi(x-Qx)$ and the first term has norm at most $\eta/2$. Both $c_x$ and $s$ vanish for $\|x\|_4\le\eta/8$, and $s=1$ whenever $c_x\ne0$.
As in~\cite[proof of Lemma~7]{hlz}, take one smooth solenoidal field $X$ of the form~\cite[(3.2)]{hlz} sweeping all $\supp c_i$ through $B_0$. Reversing time and sign retraces each path for $s^2X$.
With $\Phi^*F=(D\Phi)^\top(F\circ\Phi)$, for $s=1$ take $\Phi_\sigma^*F(\sigma)$ to be $c_x$ times a fixed cutoff on visits to $B_0$ with unit time integral on all $\supp c_i$; for $s<1$ set $F=0$.
Rescaling to $[0,\tau]$ gives
\begin{equation}\label{eq:M0}
 \dot\Phi=s^2X\circ\Phi,\qquad \Phi_0=\Phi_1=\id,\qquad
 \int_0^1\Phi_\sigma^*F(\sigma)\,d\sigma=c_x,\qquad
 (M_0,f)(t)=\tau^{-1}(s^2 X,F)(t/\tau).
\end{equation}

\emph{Step 2 (Scaling the effective drift).}
Fix $\delta=\delta(\Omega,\nu)>0$ small enough to absorb the boundary layer term in the dissipation estimate of Step~4.
For any $\tau,\rho>0$, apply~\cite[Proposition~8]{hlz} at $s=1$ with tolerance $\rho$ to obtain $J,Z,M$ with finitely many modes $k=\pm4^j$, $j\ge0$, in $Z$. Since $M$ is the sum of $J$ and a term quadratic in $PZ$, replacing $(J,Z)$ by $(s^2J,sZ)$ multiplies both $M$ and the weighted sum of squared trace norms in~\cite[(4.2)]{hlz} by $s^2$. Thus, by~\eqref{eq:M0}, $\|s^2M-M_0\|_{C_tC_x^1}=s^2\|M-\tau^{-1}X(\cdot/\tau)\|_{C_tC_x^1}\le s^2\rho$ for $0\le s\le1$.

\emph{Step 3 (Slow trajectories).}
Let $a^0$ and $a$ solve the error equation~\cite[(3.1)]{hlz} with background flow $\bar u(t_R+\cdot)$, initial value $x$, source $f$ and respective drifts $M_0$ and $s^2M$. The first has zero trace, the second the trace in~\cite[Proposition~11]{hlz}, quadratic in $sZ$. Both solutions evolve freely near $t=0$, so the history $h$ extends them smoothly to negative times.
For $b=\bar u(t_R)$ the transport solution $U$ from $x+b$ with drift $s^2X$ and force $F$ satisfies $U(1)-b=x+c_x$ by~\eqref{eq:M0}. The rescaled data have uniform smooth bounds and $X=0$ in a fixed collar. Thus $\|a^0(\tau)-x-c_x\|_4\le C\tau^{1/8}$ by~\cite[pp.~8--9]{hlz}, including the $O(\tau)$ change in the reference flow. Fix $\tau$ so that $\sup_x\|a^0(\tau)\|_4\le3\eta/4$.

Lift the $O(\rho^2)$ trace in $C_t^1C^3(\Sigma)$~\cite[p.~14]{hlz} to a solenoidal field of order $\rho^2$ in $\EE$. Fix a free history and its solution $a^0$. For nearby histories and small $\rho$, the initial state, force and drift for $a$ are close to those for $a^0$ in $V,L^2,C_tC_x^1$, respectively. After subtraction of the lift, strong stability bounds $a$ in $\EE$ and places $a(\tau)$ within $\eta/8$ of $a^0(\tau)$ in $L^4$. A finite subcover makes the bound uniform for small $\rho$.
Applying Cauchy--Schwarz to the lacunary Fourier series as in~\cite[(5.8)]{hlz}, we bound the leading boundary layer times the distance to $\Sigma$ by $C_\nu\rho$, uniformly in $s\in[0,1]$.
Choose such a $\rho$ with $C_\nu\rho<\delta$ and fix the corresponding profiles $J,Z,M$. Smoothing then bounds all derivatives uniformly in $x$.

\emph{Step 4 (Realization of the effective drift).}
For the rest of this proof, $\bar u$ denotes the shifted flow $\bar u(t_R+\cdot)$. Define the oscillatory corrector $\ell_\eps$ and solve~\eqref{error} from $v(0)=x$ with the local control $g=g_x$ given by
\begin{equation}\label{eq:physical-force}
 \ell_\eps(t)=s^2J(t)+s\eps^{-1}Z(t,t/\eps^2),\qquad
 g_x=f+(\Dt)\ell_\eps+(D\ell_\eps-(D\ell_\eps)^\top)(v+\bar u) .
\end{equation}
The skew term modifies the mixed convection so that averaging the oscillations adds $s^2(M-J)$ to $s^2J$. As in~\cite[Proposition~11]{hlz}, correct $a+P\ell_\eps$ in the interior and at the wall to obtain zero trace without changing $a$ near the endpoints. Let $w$ be $v$ minus this corrected field.
The derivative bounds make~\cite[(5.2)--(5.5)]{hlz} uniform in $x$. In~\cite[Lemma~12]{hlz}, scaling $Z$ by $s$ in $P[(D(PZ)+(D(PZ))^\top)w]$ replaces $w$ by $sw$ in the same $V$ ball. In~\cite[(6.1)]{hlz} take $U=-\bar u$.

By~\cite[(5.5), (5.14)]{hlz}, the remaining corrections add at most $K\eps$ to the weighted bound of Step~3, with $K$ independent of $x,\eps$ for fixed profiles.
Thus $C_\nu\rho+K\eps<\delta$ for small $\eps$, and we absorb the boundary layer term by Hardy's inequality.
After integrating the averaged drift $s^2M$ by parts, we use the uniform bounds on $D(s^2M)$ in $L^1_tL^\infty_x$ and $a+\bar u$ in $L^8_tL^4_x$ to choose a single dissipation threshold for all histories in the continuation argument.
The operators in the averaging estimate range over compact sets by norm continuity in $s$, time and the periodic phase.
The proof of~\cite[Proposition~13]{hlz} therefore gives, for all sufficiently small $\eps>0$, strong solutions with
\[
 \sup_x\|v(\tau)-a(\tau)\|_4\le C_*\eps^{1/4},\qquad C_*\text{ independent of }x,\eps\text{ for fixed profiles}.
\]

\emph{Step 5 (Parameter selection and continuity).}
Choose $\eps$ with $C_*\eps^{1/4}<\eta/8$. Then $\sup_x\|v(\tau)\|_4\le3\eta/4+\eta/8+C_*\eps^{1/4}<\eta$.
For fixed $\eps$,~\eqref{eq:physical-force} is affine in $v$ with smooth coefficients supported inside $(0,\tau)\times B_0$. Hence $g_x\in\cc((0,\tau)\times B_0)^3$ by smoothing. Since $f$ is linear in $c_x$ and $\ell_\eps$ polynomial in $s$, stability under lower-order perturbations implies continuity of $v$ in $\EE_0$ and of $g_x$ in $L^2$. Both $f$ and $\ell_\eps$ vanish near $x=0$.
\end{proof}
\section{From local to semiglobal feedback}\label{trackproof}
We write $V'$ for the dual of $V$ with pivot $H$, norm $\|\cdot\|_{V'}$ and pairing $\langle\cdot,\cdot\rangle$.
For $F\in H^{-1}(\Omega)^3$, $PF\in V'$ denotes the restriction of $F$ to $V$.
We use the extension $A:V\to V'$ given by $\langle Au,v\rangle=\int_\Omega\nabla u:\nabla v\,dx$.

For $U$ in the compact closure of translates in $C([0,1];C^1)$ given by~\eqref{background}, write
\[
 w=w[x,g]=w_U[x,g],\qquad w_t+\nu Aw+P(N(U,w)+N(w,U))=Pg,\qquad w(0)=x\in V .
\]

For tracking with zero initial memory, we first reduce $\|w(3/4)\|_2$. Smoothing then controls $\Vn{w(1)}$. To select finitely many laws, we need continuity with respect to $U$. Applying the Stokes estimate of~\cite[Appendix~A.1]{hlz} to the difference of the two equations, we obtain
\begin{equation}\label{eq:coeff-continuity}
 \|w_U[x,g]-w_{\widetilde U}[x,g]\|_{\EE_0}
 \le C\|U-\widetilde U\|_{C_tC^1}(\Vn x+\|g\|_{L^2_{t,x}}).
\end{equation}

By the Stokes estimate for $(4t-3)w$ (zero initial data, forcing $4w$) and the energy bound for $w$,
\begin{equation}\label{eq:last-quarter}
 g|_{(3/4,1)}=0\quad\Longrightarrow\quad
 \Vn{w(1)}\le C\|w\|_{L^2(3/4,1;H)}\le C'\|w(3/4)\|_2 .
\end{equation}
\subsection{Local feedback}\label{local}
We observe in the second quarter of each period and act in the third,
\[
\begin{gathered}
 I_o=(1/4,1/2),\quad Y(0)=0,\quad \mathcal C=DY(0),\\
 l(x)=\int_{I_o}\gamma(s)\mathcal Cw[x,0](s)\,ds,\qquad D_c g=w[0,g](1).
\end{gathered}
\]
Here $\gamma\in\cc(I_o;(\R^p)^*)$ and $D_c$ is defined for all $g\in L^2((0,1)\times\Omega)^3$. For the construction we use finite sums of $\psi(t)b(x)$ with $\psi\in\cc(1/2,3/4)$ and $b\in\cc(\omega_c)^3$. For tracking put $Kx=w[x,0](3/4)$ and $D_*g=w[0,g](3/4)$ in $H$. The map $K:V\to H$ is compact by the Stokes estimate and Rellich's theorem. For any $\eps>0$,
\begin{equation}\label{eq:reading-kernel}
 \bigcap_l\ker l\subset\ker K,\quad\overline{\operatorname{ran}D_*}=H
 \quad\Longrightarrow\quad
 \Big\|Kx+D_*\Big(\sum_j l_j(x)g_j\Big)\Big\|_2\le\eps\Vn x
\end{equation}
for some finite family of controls and linear combinations of readings. Using a finite net, we project $K$ onto a subspace of $\operatorname{ran}D_*$ within $\eps/2$ in operator norm. Choose an orthonormal basis $e_1,\ldots,e_n$ of this subspace and $g_j$ with $D_*g_j=-e_j$. Each functional $x\mapsto(Kx,e_j)$ vanishes on $\bigcap_l\ker l$, so it lies in the closed span of the readings in $V'$. We approximate it by $l_j$ within $\eps/(2(n+1))$.

For tracking, we collect the spatial tests in $\mathcal C$ and sum the weights for each test in $l_j$ to form $\gamma_j$. In each period, $s$ denotes elapsed time and $\rho\in(0,1)$ scales the initial memory $\zeta$ in the force.
\begin{equation}\label{eq:mode-law}
 \dot z_j=\rho\gamma_j(s)Y(v)-h(s)z_j,\quad g=\rho^{-1}\sum_j z_jg_j(s),\quad 0\le h\in\cc(0,1/4),\quad e^{-\int_0^{1/4}h(s)\,ds}=\rho^2 .
\end{equation}
We use $\max(\Vn x,|\zeta|_\infty)$ for tracking and $(\Vn x^2+|\zeta|_2^2)^{1/2}$ at rest. The linearized memory starts at $\delta z(0)=\zeta$. The linearized period map is
\begin{equation}\label{eq:period-map}
 \begin{aligned}
  \delta z_j(1)&=\delta z_j(1/2)=\rho(l_j(x)+\rho \zeta_j),\\
  \A(x,\zeta)&=\Big(w[x,0](1)+\sum_j(l_j(x)+\rho \zeta_j)D_cg_j,\delta z(1)\Big).
 \end{aligned}
\end{equation}
Since $g=0$ on $(0,1/2)$, for small $x$ the Stokes estimate and $\|N(v,v)\|_{L^2_{t,x}}\le C\|v\|_{\EE_0}^2$ yield
\[
 \|v\|_{\EE_0((0,1/2))}\le C\Vn x,\qquad
 \|v-w[x,0]\|_{\EE_0((0,1/2))}\le C\Vn x^2 .
\]
Taylor's formula for the smooth outputs used here and~\eqref{eq:mode-law} imply
\[
 z_j(1)-\delta z_j(1)
 =\rho\int_{I_o}\gamma_j(s)\big(Y(v(s))-\mathcal Cw[x,0](s)\big)\,ds
 =O(\rho\Vn x^2).
\]
Thus for $g_{\rm lin}=\sum_j(l_j(x)+\rho\zeta_j)g_j$ we have $\|g-g_{\rm lin}\|_{L^2_{t,x}}\le C\Vn x^2$.
For small $(x,\zeta)$ the same Stokes estimate on the full period gives $\|v\|_{\EE_0}\le C\|(x,\zeta)\|$. At time one,
\[
 v(1)-w[x,g_{\rm lin}](1)
 =\big(v(1)-w[x,g](1)\big)+D_c(g-g_{\rm lin}).
\]
The two terms are bounded in $V$ by $C\|v\|_{\EE_0}^2$ and $C\Vn x^2$, respectively. Together with the memory estimate this bounds the remainder in~\eqref{eq:period-map} by $C\|(x,\zeta)\|^2$, uniformly over the compact family of translates for fixed $\rho$ and finitely many control laws.
Fix $C$ large enough for both the quadratic remainder bound and the estimate within each period. For $\|\A\|\le q=e^{-\lambda}$ let $b>0$ be a radius on which these estimates hold and $r_*=\min(b/2,q(1-q)/(4C+1))$. Then
\[
 r_k=\|(v(k),z(k))\|_{V\times\R^n}\le 2r_*\quad\Longrightarrow\quad r_{k+1}\le qr_k+Cr_k^2 .
\]
For $r_0\le r_*$ we have $r_k\le r_0q^k(2-q^k)$ by induction. Equality holds initially, and $r_k\le 2r_0q^k\le 2r_*$ implies $Cr_k^2\le 4Cr_0^2q^{2k}\le r_0q^{k+1}(q^k-q^{k+1})$. Within each period we therefore have
\begin{equation}\label{trackstep}
 \|v\|_{\EE_0((k,k+1))}+\sup_{[k,k+1]}|z|\le Cr_k
 \le 2Cq^kr_0\le 2Ce^\lambda e^{-\lambda t}r_0\qquad(k\le t\le k+1).
\end{equation}

With $(w\otimes a)_{ij}=w_i a_j$ and rowwise divergence, linearizations and differences of free flows satisfy Fabre's condition~\cite[(1.5)]{fabre} with coefficients
\begin{equation}\label{eq:lin-div}
 N(a,w)+N(w,b)=\Div(w\otimes a+b\otimes w),\qquad
 a^j_{kl}=0,\quad b^j_{kl}=a_k\delta_{jl}+b_j\delta_{kl}.
\end{equation}

For tracking we allow all $\mathcal Cv=(v,\phi)$, $\phi\in\cc(\omega_o)^3$, and $\gamma\in\cc(I_o)$.
For the pressure of zero mean, Poincar\'e's inequality and the equation give $\|\pi\|_{L^2_{t,x}}\le C\|\nabla\pi\|_{L^2_{t,x}}\le C'\|w[x,0]\|_{\EE_0}$.
If all readings vanish, $w[x,0]=0$ on $I_o\times\omega_o$, hence on $I_o\times\Omega$ by~\cite[Theorem~1.4]{fabre} after rescaling time. Thus $Kx=0$ by forward uniqueness.
If a datum in $H$ at $3/4$ annihilates $\operatorname{ran}D_*$, its backward adjoint vanishes on $\omega_c$ just before $3/4$ by duality against products. Unique continuation on shorter intervals as in~\cite[proof of Proposition~1.6]{fabre} and continuity at $3/4$ imply that the datum is zero.

With $L=C'$ in~\eqref{eq:last-quarter} and $\eps=q/(4L)$ in~\eqref{eq:reading-kernel}, the terminal velocity operator for $\zeta=0$ has norm at most $q/4$ for $U$ and below $q/2$ for nearby flows by~\eqref{eq:coeff-continuity}. We assign a block of sensors and actuators to each member of a finite subcover. Let $J\ge0$ bound the norms of $x\mapsto(l_j(x))_j$ and $\zeta\mapsto\sum_j\zeta_jD_cg_j$ over this cover. For $\rho=\min(1/2,q/(4(J+1)))$, the two components in~\eqref{eq:period-map} have norms at most $q/2+J\rho$ and $\rho^2+J\rho$, both below $q$.
We choose $h$ supported in $(1/32,1/16)$. In each period we use a block whose neighborhood contains the current translate of the reference flow. The unused coordinates are damped by $h$.
\subsection{Spectral bounds at rest}\label{spectral}
Write $S(t)=e^{-t\nu A}P$ for the projected Stokes semigroup and use the same notation for its extension to $V'$ by duality.
The adjoint of $B$ is given by $B^*u=\big((b_i,u)\big)_{i=1}^m$ for $u\in L^2(\Omega)^3$.
\begin{proposition}\label{prop:spectral}
Fix $\lambda>0$ and consider~\eqref{eq:ns} and~\eqref{law} at rest with $Y$ Fr\'echet differentiable at zero on $L^2(\omega_o)^3$ and $\mathcal C=DY(0)$.
If~\eqref{decay} holds in a neighborhood of zero in $V$, then
\begin{equation}\label{eq:necessary-ranks}
 \ker\mathcal C\cap E_a=\{0\},\qquad P_aB(\R^m)=E_a
 \quad(a<\lambda),\qquad \min(m,p)\ge d_\lambda ,
\end{equation}
where $P_a:L^2\to E_a$ is the orthogonal projection.
Conversely, let $Y$ be smooth with $Y(0)=0$. If $\mathcal C=DY(0)$ and $B$ satisfy~\eqref{eq:necessary-ranks}, there exists a local feedback~\eqref{eq:mode-law} with $\|\A\|\le e^{-\lambda}$ on $V\times\R^n$, yielding~\eqref{trackstep} with $q=e^{-\lambda}$.
\end{proposition}
\begin{proof}
Take $0\ne e\in E_a$, $a<\lambda$, $u(0)=\delta e$, and $w(t)=u(t)-\delta e^{-at}e$.
We measure the memory difference $Z$ from the solution for $u(0)=0$, whose projected force vanishes by~\eqref{decay}. By~\eqref{law} and~\eqref{decay},
\[
 \|PN(u,u)\|_{V'}\le\|u\|_4^2=O_T(\delta^2),\qquad
 \mathcal Ce=0\implies |\dot Z|+\|Pg\|_2\le C_T(|Z|+\|w\|_2)+o_T(\delta).
\]
The nonlinear term in Duhamel's formula for $w$ is $O_T(\delta^2)$ since $\|S(t)\|_{V'\to H}\le Ct^{-1/2}$. If $\mathcal Ce=0$, Gronwall's inequality for $\|w\|_2+|Z|$ gives $\|w(T)\|_2=o_T(\delta)$. If $B^*e=0$, the force is orthogonal to $e$, so $(w(T),e)=O_T(\delta^2)$. In either case, by $(e,y)_V=(a/\nu)(y,e)$ and~\eqref{decay},
\[
 e^{-aT}\Vn e^2=\lim_{\delta\downarrow0}\frac{a(u(T),e)}{\nu\delta}
 \le M_R e^{-\lambda T}\Vn e^2 .
\]
This is impossible for $T=(M_R+1)/(\lambda-a)$, since $e^{(\lambda-a)T}=e^{M_R+1}>M_R$. Both kernels thus meet $E_a$ trivially, proving~\eqref{eq:necessary-ranks}.

Conversely, assume~\eqref{eq:necessary-ranks}. To decouple $E_\lambda$ from the memory in~\eqref{eq:period-map}, take $\gamma(s)$ and $g(1-s)$ orthogonal to $e^{-\lambda s}$. Extend arbitrary $\gamma_0\in\cc(I_o;(\R^p)^*)$ and $\psi\in\cc(I_o;\R^m)$ by zero and set
\begin{equation}\label{eq:mode-moments}
 K=-S(1)\sum_{a<\lambda}P_a,\qquad
 \gamma(s)=(\partial_s-\lambda)\gamma_0(s),\qquad g(1-s)=B(\partial_s-\lambda)\psi(s).
\end{equation}
Take $(M,y)=(\mathcal C,x)$ with $x\in\bigcap_l\ker l$ or $(M,y)=(B^*A,z)$ with $z\perp_V\operatorname{ran}D_c$, using only the tests in~\eqref{eq:mode-moments}. Integration by parts, with $(S(s)g,z)_V=(g,AS(s)z)$ in the second case, gives
\[
 0=M(\nu A-\lambda)S(s)y=\sum_a (a-\lambda)e^{-as}MP_a y\quad(s\in I_o),\qquad B^*AP_a=(a/\nu)B^*P_a .
\]
For $s=1/4+t$ the coefficients of $e^{-at}$ are absolutely summable by Cauchy--Schwarz and the factor $e^{-a/4}$. Thus the sum vanishes on $\Re t>0$ by analyticity. If $a$ were the smallest eigenvalue with a nonzero coefficient, multiplying by $e^{at}$ and letting $t\to+\infty$ would give a contradiction by dominated convergence. Hence $P_a y=0$ for $a<\lambda$ by~\eqref{eq:necessary-ranks}.

The closed spans in $V$ of the Riesz representatives of the readings and of the terminal responses each contain all slow modes. We expand $K$ in a $V$-orthonormal basis of slow modes and approximate both factors of each rank-one term. The maps $\mathsf F x=(l_j(x))_j$ and $\mathsf G\zeta=\sum_j\zeta_jD_cg_j$ satisfy $\|\mathsf G\mathsf F-K\|<\eps=(q-b)/2$, where $b<q=e^{-\lambda}$ bounds $e^{-a}$ for $a>\lambda$ by discreteness. By~\eqref{eq:mode-moments}, $\mathsf F E_\lambda=0$ and $\operatorname{ran}\mathsf G\perp_V E_\lambda$. Thus~\eqref{eq:period-map} acts as $qI$ on $E_\lambda\times\{0\}$ and preserves its orthogonal complement, where
\[
 \|\A\|_\perp\le b+\eps+\rho(\|\mathsf F\|+\|\mathsf G\|+1)<q
\]
for small $\rho>0$ by the triangle inequality. Orthogonality yields $\|\A\|\le q$.
\end{proof}

To justify Remark~1.4, observe that any free solution with identically zero readings solves the closed loop with the memory for zero data. By uniqueness on compact intervals it agrees with the global controlled solution for a ball containing its initial datum and thus extends past any finite maximal time.

\subsection{From local to semiglobal stabilization}\label{choose}
We start local feedback at $T_R=t_R+1$ with the radius $r_*$ chosen in Section~\ref{local}.
Let $g=0$ on $[s,s+\theta]$, where $0\le s\le2$ and $1/3\le \theta\le1$. Since $u$ and $\bar u$ have the same force, their initial difference contributes $S(t-s)v(s)$ to Duhamel's formula for~\eqref{error}. By~\cite[Appendix~A.1 and proof of Lemma~5]{hlz} and~\eqref{stokes}, as long as $\|v\|_4\le1$,
\[
 \begin{aligned}
 \|v(t)\|_4
 &\le \|S(t-s)v(s)\|_4+C\int_s^t(t-r)^{-7/8}
       \big(2\|\bar u(r)\|_4+\|v(r)\|_4\big)\|v(r)\|_4\,dr\\
 &\le C\|v(s)\|_4+C\int_s^t(t-r)^{-7/8}\|v(r)\|_4\,dr .
 \end{aligned}
\]
By~\eqref{background}, $C$ is independent of $s,\theta$. On each interval of length at most $h$ with $8Ch^{1/8}\le1/2$, we absorb the contribution from that interval and bound the earlier part as in~\eqref{eq:recovery}. At most $\lceil 1/h\rceil$ steps yield $\sup_{[s,s+\theta]}\|v\|_4\le C'\|v(s)\|_4$ by continuation for $\|v(s)\|_4\le a$ with $C'a<1$.
The weighted estimate following~\eqref{eq:recovery} applied to $u,\bar u$ on $[s+\theta-1/4,s+\theta]$ then yields $\Vn{v(s+\theta)}\le C_0\|v(s)\|_4$ uniformly in $s,\theta$.
Take $s=t_R+\tau$, $\theta=1-\tau$ and $\eta=\min(a,r_*/C_0)/2$. Then
\begin{equation}\label{eq:free-terminal}
 \forall\,\tau\in(0,2/3):\qquad \|v(t_R+\tau)\|_4<\eta\quad\Longrightarrow\quad\Vn{v(t_R+1)}<r_*/2 .
\end{equation}
Fix a ball $B_0\Subset\omega_c$. Apply Lemma~\ref{lem:selection} with tolerance $\eta/4$ to fix $0<\tau\le\min(1/6,T-t_R)$ and a continuous choice of forces $g_x$. For $h\in\mathcal H$, set
\[
 x(h)=h(t_R),\qquad I_R=(2t_R/3,3t_R/4),\qquad
 p_{\chi,j}(h)=\int_{I_R}\chi(t)Y_j(h(t))\,dt\quad(\chi\in\cc(I_R)).
\]
For Theorem~\ref{sharp} only $Y_1$ is needed here. For Theorem~\ref{tracking}, $j$ initially indexes all local linear tests $v\mapsto(v,\phi)$ with $\phi\in\cc(\omega_o)^3$.
\begin{proposition}\label{prop:gluing}
Suppose the full collection $\{p_{\chi,j}\}$ determines $x(h)$ on $\mathcal H$. Then there exist finitely many readings $\mathbf p=(p_1,\dots,p_N)\in\R^N$ and a smooth auxiliary force $f(t,\mathbf p)=\sum_i\beta_i(t,\mathbf p)\widetilde b_i$ with $\beta_i\in\cc((0,\tau)\times(\R^N\setminus\{0\}))$ and $\widetilde b_i\in\cc(B_0)^3$ such that
\begin{equation}\label{eq:preliminary}
 \dot p_i=\chi_i(t)Y_{j_i}(v),\qquad g(t)=f(t-t_R,\mathbf p(t)),\qquad
 \sup_{h\in\mathcal H}\|v(t_R+\tau)\|_4<\eta/2 .
\end{equation}
Here $\mathbf p(0)=0$. Since each $\chi_i$ is supported in $I_R$, a trajectory with history $h$ satisfies $\mathbf p(t)=\mathbf p(h):=(p_{\chi_i,j_i}(h))_{i=1}^N$ for $t\ge t_R$. Switching from~\eqref{eq:preliminary} to the local feedback at $T_R=t_R+1$ gives $\Vn{v(t)}\le M_R e^{-\lambda t}\Vn{v_0}\ (t\ge0)$ for $\Vn{v_0}\le R$. For each replacement on $(t_R,t_R+\tau)$ uniformly Lipschitz in $\mathbf p$ and zero at $\mathbf p=0$, this holds for some $M_R$ if each $h\in\mathcal H$ yields a strong solution through $t_R+\tau$ and $\sup_{\mathcal H}\|v(t_R+\tau)\|_4<\eta$.
\end{proposition}
\begin{proof}
For $\eps>0$ the pairs in $\mathcal H^2$ with $\|g_{x(h)}-g_{x(k)}\|_{L^2}\ge\eps/4$ form a compact set covered by the open sets on which $p_{\chi,j}(h)\ne p_{\chi,j}(k)$. The readings from a finite subcover satisfy $|\mathbf p(h)-\mathbf p(k)|_\infty\ge\delta>0$ there by compactness ($\delta=1$ for the empty set). We cover their range by balls centered at $\mathbf p(k)$, of radius $\delta$ at the origin and $\min(\delta,|\mathbf p(k)|_\infty/2)$ elsewhere. At the origin we assign zero force, within $\eps/4$ of $g_{x(k)}$ by comparison with the zero history. At other centers we use $g_{x(k)}$ or an approximation within $\eps/4$. With a smooth partition of unity subordinate to a finite subcover, the resulting force vanishes near zero and has error below $\eps$.

Set $\delta_0=\eta/(4(1+\|V\hookrightarrow L^4\|))$. For tracking we use the dense span of smooth compactly supported products on $(0,\tau)\times B_0$. By compactness and stability the terminal error is below $\delta_0$ in $V$ for small $\eps$. At rest we retain $g_{x(k)}$ at nonzero centers and keep the terminal error below $\delta_0/2$. On the compact range of readings the same partition argument approximates the force by a finite sum of smooth products vanishing near zero. The additional terminal error in $V$ is uniformly below $\delta_0/8$, leaving $\delta_0/8$ for the fixed actuators in Section~\ref{finish}. In both cases $\eta/4+\|V\hookrightarrow L^4\|\delta_0<\eta/2$.

The local memory $z$ remains zero until~\eqref{eq:free-terminal} permits the switch at $T_R$. We multiply the shifted local law by a smooth cutoff rising from zero to one while the law still vanishes. An unused memory coordinate ensures $n\ge1$, and we take $M_R\ge1$. Since the readings are taken during free evolution and $Y(0)=0$, the estimate for free solutions in Section~\ref{returns} and the smoothness of $Y$ on the compact set of observed states imply $|\mathbf p|\le C_R\Vn{v_0}$.

The constants in the following estimates may depend on the chosen replacement. On the range of the readings, the force is Lipschitz as a map into $L^2$. Thus the pairs $(x(h),g)$ form a compact set with $D_h=\Vn{x(h)}+\|g\|_{L^2}\le C_R\Vn{v_0}$. On $[t_R,T_R]$ stability bounds the solution by $CD_h$ for $D_h\le d_0$ small. For $D_h\ge d_0$, compactness and continuous dependence yield the same bound after increasing $C$. Uniqueness holds on each interval. With $k=\lfloor t-T_R\rfloor$, we infer from~\eqref{trackstep} that
\[
 \sup_{0\le s\le T_R}\Vn{v(s)}\le C'_R\Vn{v_0},\qquad
 \Vn{v(t)}\le C q^k\Vn{v(T_R)}\le C_R e^{\lambda(T_R+1-t)}\Vn{v_0}\quad(t\ge T_R).\qedhere
\]
\end{proof}

\begin{proof}[Proof of Theorem~\ref{tracking}]
For local linear tests,~\eqref{eq:lin-div}, unique continuation and forward uniqueness for differences of free solutions determine the endpoints. We apply Proposition~\ref{prop:gluing} with the law for $U=\bar u(T_R+k+\cdot)$ in period $k$. We combine both sets of sensors and actuators and append one zero sensor and one zero actuator. Adding $\bar u$ recovers the solution with force $f_0+g$.
\end{proof}

At rest take $B_0\Subset\{b_1\ne0\}$. We next approximate the auxiliary terminal state within $\eta/4$ in $L^4$ using $d$ fixed actuators.
\section{A fixed family of local actuators}\label{act}

Local feedback requires $B^*$ to be injective on each slow eigenspace. Averaging the quadratic terms generated by the waves in~\eqref{eq:column-leading} forces the symmetric gradient of the dual field to vanish where $b_1\ne0$. We therefore also require injectivity on the space $\mathfrak r$ of rigid fields tangent to $\Sigma$.
\begin{proposition}\label{prop:actuators}
For $\lambda>0$ with $d=d_\lambda\ge2$, there exist solenoidal profiles $b_1,\dots,b_d\in\cc(\omega_c)^3$ with $b_1=X$, $PN(X,X)=0$, and $U=\{X\ne0\}\Subset\omega_c$ connected with smooth boundary, satisfying $\supp b_i\subset\overline U$ for $1\le i\le d$ and the rank conditions
\begin{equation}\label{eq:joint-ranks}
 P_aB(\R^d)=E_a\quad(a<\lambda),\qquad
 \ker B^*\cap\mathfrak r=\{0\},
\end{equation}
together with an orthonormal basis of $\R^3$ whose vectors $\xi$ satisfy $X\cdot\xi\ne0$ a.e.\ on $U$. Set $Lw=X\cdot\nabla w+(2P-I)(w\cdot\nabla X)$. For each such $\xi$, there is a countable family of fields $\chi\in\cc(\{X\cdot\xi\ne0\};\xi^\perp)$, dense in $L^4(U;\xi^\perp)$, such that
\begin{equation}\label{eq:column-leading}
 \inf_{j=4,8,\dots,\ \kappa\ge1}
 \big(\kappa^{-1}+\|\kappa^{-1}L^jb_2-\chi\cos(\kappa\xi\cdot x)\|_4\big)=0 .
\end{equation}
\end{proposition}
\begin{proof}
Rigid motions preserving $\Omega$ fix its centroid $\bar x$, so $\mathfrak r\subset\{a\times(x-\bar x):a\in\R^3\}$. If $\dim\mathfrak r>d$, then $\dim\mathfrak r=3$ and $d=2$. All rotations about $\bar x$ commute with $A$. On a two-dimensional slow eigenspace their infinitesimal generators are skew, hence commute. Each coordinate generator is a commutator, so acts as zero. For an eigenfield $v$, put $y=x-\bar x$, $S_{ij}y=y_j e_i-y_i e_j$. Summing the $i$th components of $Dv\,S_{ij}y=S_{ij}v$ over $i$, we find $-(Dv)^\top y=2v$ since $\Div v=0$. Hence $v=-\nabla(v\cdot y)$, impossible for a nonzero field in $H$. Thus $\dim\mathfrak r\le d$.

For small $\eps>0$, Gavrilov's steady Euler flow $(u,\pi_0)$~\cite[proofs of Lemmas~2 and~4, and (6)]{gav} has positive azimuthal velocity on the connected shell $\eps<\pi_0<2\eps$. Its boundary is smooth since the pressure minimum is nondegenerate in a meridional section. A smooth cutoff gives
\[
 X_0=\chi(\pi_0)u,\quad\{\chi\ne0\}=\{\chi>0\}=(\eps,2\eps),\quad u\cdot\nabla\pi_0=0,\quad (X_0\cdot\nabla)X_0=-\chi(\pi_0)^2\nabla\pi_0,
\]
with angular momentum $\mu=\int_{\R^3}x\times X_0\,dx$ satisfying $\mu_3=\int_{\R^3}\sqrt{x_1^2+x_2^2}\,(X_0)_\varphi\,dx>0$, where $(X_0)_\varphi$ is the azimuthal component.
For smooth $e$, expand $Q^\top e(y+hQx)$ in $h$. The constant and symmetric linear terms are gradients in $x$, hence orthogonal to $X_0$. Pairing the skew term $\tfrac h2(Q^\top\curl e(y))\times x$ with $X_0$ and using the Jacobian $h^3$, we obtain
\[
 X(y+hQx)=QX_0(x),\quad Q\in SO(3),\quad(X,e)=\tfrac12 h^4(Q\mu)\cdot\curl e(y)+O(h^5).
\]
Rotations have constant curl. For $e\in E_a$, $\curl e$ is analytic since $-\nu\Delta\curl e=a\curl e$, and $\curl e\equiv0\implies\Delta e=0\implies e=0$.
Take one $e\ne0$ in each slow eigenspace and in $\mathfrak r$ if nontrivial, choose $y\in\omega_c$ where all these curls are nonzero, and rotate $\mu$ by $Q$ to avoid the great circles normal to them. For small $h>0$,
\[
 b_1=X,\quad(Q\mu)\cdot\curl e(y)\ne0,\quad (X,e)\ne0,\quad PN(X,X)=0 .
\]
Curls of tests in $U$ separate each space, so we can complete the first column to full rank on each. The product of the corresponding minors is a nonzero polynomial, so a common completion exists. Interpolation with it proves density among smooth solenoidal columns supported in $\overline U$. Full rank is open. Rotate the axes about $(1,1,1)$ using the tangent of the half angle. At each $x\in U$, the dot products with $X(x)$ have numerators of degree at most two, none identically zero since each orbit spans $\R^3$. Fubini gives one basis valid a.e.

For smooth tangent solenoidal fields $Lw=P(N(X,w)+N(w,X))$ since $[X,w]$ is solenoidal and tangent. For each $\xi,\chi$ and integer $m\ge1$, we require that the $L^4$ error in~\eqref{eq:column-leading} be less than $1/m$ for some $\kappa>m$ and some positive integer $j$ divisible by four. This is open in $C^\infty$ by Neumann regularity. For density in $C^r$ take $j>r+1$ and add
\[
 w_\kappa=\kappa^{-j}\curl\Big(\frac{(\chi\times\xi)\sin(\kappa\xi\cdot x)}{(X\cdot\xi)^j}\Big),\qquad
 \|w_\kappa\|_{C^r}=O(\kappa^{r+1-j}),
\]
extending by zero. To track the leading term through $P$, take a smooth interior amplitude $A_0$, $A_1=A_0\times\xi$ and $h=h(\xi\cdot x)$ of amplitude $1/\kappa$ with $h'$ a sine or cosine of frequency $\kappa$. By the product rule,
\[
 P(h'A_0)=\curl(hA_1)-P\big(h[\nabla(\xi\cdot A_0)+\curl A_1]\big).
\]
The leading term has coefficient $A_0-\xi(\xi\cdot A_0)$. After $N$ iterations the remainder is $\kappa^{-N}$ times a projected wave. Its $C^p$ norm is $O(\kappa^{s_p-N})$ since continuity of $P$ requires only finitely many derivatives $s_p$. For fixed $j$, choose $p$ so that $\|L^i u\|_4\le C_j\|u\|_{C^p}$ for $0\le i\le j$, by continuity on smooth fields. At each projection we take $N>s_p+j$ so that even a prefactor $\kappa^j$ leaves an $O(\kappa^{-1})$ error in $L^4$ after all remaining applications of $L$.

The leading cosine in $\kappa^{-1}w_\kappa$ has amplitude $\kappa^{-j}\chi/(X\cdot\xi)^j$. At each step,
\[
 \begin{aligned}
 L(A_0\cos(\kappa\xi\cdot x))
 &=-\kappa(X\cdot\xi)A_0\sin(\kappa\xi\cdot x)
   +(X\cdot\nabla A_0)\cos(\kappa\xi\cdot x)\\
 &\quad +(2P-I)\big((A_0\cdot\nabla X)\cos(\kappa\xi\cdot x)\big).
 \end{aligned}
\]
Expanding the projection as above, neither of the last two terms raises the power of $\kappa$. The same holds for a sine. Thus only $j$ successive differentiations of the phase can contribute at order one. They preserve transversality and restore the cosine since $4\mid j$. Including $\kappa^{-1}L^jb_2$, we obtain
\begin{equation}\label{eq:stress-limit}
 \kappa^{-1}L^j(b_2+w_\kappa)=\chi\cos(\kappa\xi\cdot x)+O_{L^4}(\kappa^{-1}).
\end{equation}
Baire's theorem applied to all $\xi,\chi,m$ and the rank conditions gives~\eqref{eq:joint-ranks} and~\eqref{eq:column-leading}.
\end{proof}

For Remark~\ref{rem:ball}, local tests separate points of each $E_a$, $a<\lambda$, by analyticity. At each step choose a nonzero vector in each remaining nontrivial kernel. A single local test pairs nontrivially with all these vectors, since finitely many proper hyperplanes cannot cover the test space. Each nontrivial kernel thus loses one dimension. After $d$ steps the observations are jointly injective on each $E_a$.

\subsection{Simulation by oscillations}
Fix $T>0$ and a compact set $\mathcal G\subset V\times\R^N$. For $(x_0,\mathbf p)\in\mathcal G$, let $u_f$ denote the strong solution of~\eqref{error} at rest, whenever it exists, with initial datum $x_0$ and smooth force $f(t,\mathbf p,x)$. We take
\[
 c\in\cc((0,T)\times(\R^N\setminus\{0\})),\qquad \gamma\in\cc((0,T)\times(\R^N\setminus\{0\});\R^d).
\]
Following~\cite{as,sh}, we seek to replace $c^2q$ by oscillating controls. We say that $q\in H$ admits replacement by the fixed actuators if the following holds. Let $a(t,\mathbf p,x)$ be smooth and $c$ as above, and suppose that $u_{a+c^2q}$ exists through $T$ on $\mathcal G$. For every $\eps>0$, there is a single map $\gamma$ as above such that $u_{a+B\gamma}$ exists through $T$ for all $(x_0,\mathbf p)\in\mathcal G$ and
\begin{equation}\label{eq:replacement}
 \sup_{\mathcal G}\|u_{a+B\gamma}(T)-u_{a+c^2q}(T)\|_V<\eps .
\end{equation}
\begin{proposition}\label{prop:simulation}
For the actuators of Proposition~\ref{prop:actuators}, the replacement property~\eqref{eq:replacement} holds for both signs in
\begin{equation}\label{allforces}
 q=\pm Pf,\qquad f\in\cc(B_0)^3,\qquad B_0\Subset U\ \text{a ball}.
\end{equation}
\end{proposition}
\begin{proof}
We prove a stronger replacement property for the fields in~\eqref{allforces}.
We allow $q\in H$, continuous data $x_0,\mathbf p$ on a compact metric space and $L^2(\Omega)^3$-valued forces $a$ jointly continuous in time and the parameter. For $c\in\cc((0,T)\times\R^N)$ we require $\gamma\in\cc((0,T)\times\R^N)^d$ to vanish near $\mathbf p=0$ whenever $c$ does. Call $q$ a generator if it admits~\eqref{eq:replacement} under these conditions for all such data. Write $\mathcal K_V$ for the closure of the generators in $V'$.

Set $\B(v,w)=P\Div(w\otimes v)$, $\mathcal IF(t)=\int_0^t S(t-s)F(s)\,ds$. By duality and spectral interpolation,
\begin{equation}\label{stokes}
 \|\B(v,w)\|_{V'}\le\|v\|_4\|w\|_4,\qquad \|S(t)\|_{V'\to L^4}\le Ct^{-7/8}.
\end{equation}
For a comparison path $\widetilde u$ starting at $x_0$ with $\|\widetilde u\|_{C_tL^4}\le M$, stop when $e=u_f-\widetilde u$ first reaches norm one in $L^4$ or at $T$. Put $D=\|\widetilde u-S(\cdot)x_0-\mathcal I(f-\B(\widetilde u,\widetilde u))\|_{C_tL^4}$. Up to this time, splitting the mild equation at $s$ gives
\begin{equation}\label{eq:recovery}
 \|e(t)\|_4\le D+C_M\big(T^{1/8}\sup_{[0,s]}\|e\|_4+(t-s)^{1/8}\sup_{[s,t]}\|e\|_4\big).
\end{equation}
For $(\|e\|_4-D)_+$ the same estimate holds with $D$ multiplied by $1+2C_MT^{1/8}$. This function starts at zero. Absorb the last term on short intervals and iterate. Thus $\sup\|e\|_4\le C_{M,T}D$, which ensures continuation to $T$ for small $D$.

If $\widetilde u$ is strong with the same force on $[t_0,T]$, $t_0<T$, enlarge $M$ to bound its $V$ norm there. Write $E=\Vn e^2$, $Z=\|Ae\|_2$. By interpolation the nonlinear difference has $L^2$ norm at most $C_M(\|\nabla e\|_4+\|e\|_\infty)\le C'_M E^{1/8}Z^{3/4}$. Testing with $Ae$ and using Young's inequality, we get $E'+\nu Z^2\le C_ME$. The preceding $L^4$ estimate implies $E=(e,Ae)\le C_{M,T}DZ$. Multiplying by $(t-t_0)^2$ and using
\[
 2(t-t_0)E\le \frac{\nu}{2}(t-t_0)^2 Z^2+C_{M,T,\nu}D^2,
\]
we obtain
\[
 \frac{d}{dt}\big[(t-t_0)^2E\big]\le C_M(t-t_0)^2E+C_{M,T,\nu}D^2 .
\]
The weighted energy vanishes at $t_0$, so Gronwall's inequality yields $\Vn{e(T)}\le C_{M,T,t_0}D$.

The generators form a convex cone containing $\pm b_i$. Rescale $c$ for positive multiples and replace the summands successively, including all other terms in $a$ and allowing half the error at each step. Every $q\in\mathcal K_V\cap H$ is a generator. Indeed, for generators $q_j\to q$ in $V'$ the defect of $u_{a+c^2q}$ for force $a+c^2q_j$ is at most $C_T\|c\|_\infty^2\|q-q_j\|_{V'}$ by~\eqref{stokes}. The forces agree near $T$, so stability on the compact family and the preceding estimates imply uniform convergence at $T$ in $V$. It suffices to replace one $q_j$ for large $j$. If $q$ and $-q$ are generators, we can simulate $\beta q$ for any $\beta\in\cc((0,T)\times\R^N)$ by writing $4\beta=(\chi+\beta)^2-(\chi-\beta)^2$, where $\chi\in\cc((0,T)\times\R^N)$ is a cutoff equal to one on $\supp\beta$ and supported away from $\mathbf p=0$ whenever $\beta$ is.

For $q\in C^\infty(\overline\Omega)^3\cap H$, we use the oscillation $w=\sqrt2 c\sin(\ell t)$ to generate $-\B(q,q)$ from $\pm q$. We approximate $wq$ by $\mathcal I(w'q)$ in~\eqref{eq:resolvent}. Even if $q$ has nonzero tangential trace, we have
\begin{equation}\label{eq:osc-convolution}
 \|\nu AS(t)q\|_4\le C_{q,T}t^{-39/40}\qquad(0<t\le T).
\end{equation}
We first prove $\|S(t)q-q\|_4=O(t^{1/8})$ and then use finite differences.
Let $r$ be inward distance, $n_0=\nabla r$ and $\chi$ a collar cutoff with $\chi=1$ near $\Sigma$. Define $\varphi(z)=(\pi\nu)^{-1/2}\int_z^\infty e^{-s^2/(4\nu)}\,ds$ and $\Phi(z)=\int_0^z\varphi(s)\,ds$. Set
\[
 Q(t)=q-\Div\big[\chi\sqrt t\,\Phi(r/\sqrt t)(q\otimes n_0-n_0\otimes q)\big].
\]
By skew symmetry $\Div Q=0$, and $\Tr Q=0$ since $\varphi(0)=1$ and $q\cdot n_0=0$ on $\Sigma$. In $L^4$ the $\varphi(r/\sqrt t)$ term of $Q-q$ is $O(t^{1/8})$ by normal integration and the rest $O(\sqrt t)$. As $2\nu \varphi''+z\varphi'=0$ cancels the $t^{-1}$ terms and $\Phi,z\varphi,\varphi'$ are bounded, $\|(\partial_t-\nu\Delta)Q\|_2=O(t^{-1/2})$. Apply Duhamel's formula from $0^+$ with $\|S(t)\|_{H\to L^4}\le Ct^{-3/8}$ by interpolation~\cite{giga} and $\int_0^t(t-s)^{-3/8}s^{-1/2}\,ds=Ct^{1/8}$.

For $0<t\le1/6$ take $h=t^{11/10}$, $p(z)=\sum_{j=1}^5 z^j/j$. Since constants cancel, $h^{-1}S(t)p(I-S(h))q$ is $O(t^{1/8}/h)=O(t^{-39/40})$ in $L^4$. Integrating $[z-p(1-e^{-z})]'=(1-e^{-z})^5\le z^5$ on $[0,hx]$, we find
$e^{-tx/2}|x-h^{-1}p(1-e^{-hx})|\le h^5x^6e^{-tx/2}\le h^5(12/t)^6$ for $x\ge0$. Since $\|S(t/2)\|_{H\to L^4}\le Ct^{-3/8}$, the error for $\nu AS(t)q$ is $O(h^5t^{-6-3/8})=O(t^{-7/8})$. Smoothing extends~\eqref{eq:osc-convolution} to larger $t$.

Integration by parts now gives
\begin{equation}\label{eq:resolvent}
 \mathcal I(w'q)(t)=w(t)q-\int_0^t\nu AS(t-s)q\,w(s)\,ds=w(t)q+o_{C_tL^4}(1).
\end{equation}
Fix $0<\delta<T$. By~\eqref{eq:osc-convolution} the integral over $t-s<\delta$ is $O(\delta^{1/40})$. For jointly continuous $V'$-valued amplitudes,~\eqref{stokes} yields $O(\delta^{1/8})$ there. On $t-s\ge\delta$ we approximate the kernel and, in the latter case, the amplitude by step functions. By uniform continuity one mesh in $s$ suffices for all $t$ and parameters. We fix it before letting $\ell\to\infty$. On each interval integration by parts yields $|\int c\sin(\ell s)\,ds|\le(2\|c\|_\infty+\int|c'|)/\ell$ uniformly in $\mathbf p$, and each sine or cosine integral is $O(1/\ell)$.

For such $q$ with $\pm q\in\mathcal K_V$, take
\begin{equation}\label{eq:osc-residual}
 u=u_{a-c^2\B(q,q)},\qquad \widetilde u=u+wq,\qquad f=a+w'q .
\end{equation}
When $u$ is strong through $T$,~\eqref{eq:resolvent} cancels $wq$ up to $o(1)$. The remaining defect is $\mathcal I$ applied to
\[
 w[\B(u,q)+\B(q,u)]-c^2\cos(2\ell t)\B(q,q).
\]
The convolution tends uniformly to zero. Near $T$, $\widetilde u=u$ and $f=a$, so the terminal estimate applies. For large $\ell$ the terminal error is below $\eps/2$. We then use both signs to replace $w'q$ within $\eps/2$. Thus
\begin{equation}\label{eq:cone-condition}
 \pm q\in\mathcal K_V\implies -\B(q,q)\in\mathcal K_V,\qquad
 -\B(h^{-1}X\pm hq,h^{-1}X\pm hq)\xrightarrow{h\downarrow0}\mp Lq .
\end{equation}
Since $\B(X,X)=0$, we have $\pm L^jb_2\in\mathcal K_V$ by induction. Fix an axis $\xi_i$ of the basis in Proposition~\ref{prop:actuators}. For each test in~\eqref{eq:column-leading} with $\xi=\xi_i$, take $q=\kappa^{-1}L^jb_2$ along a minimizing sequence. Let $v\in V$ satisfy $\langle F,v\rangle\le0$ for every $F\in\mathcal K_V$. Applying~\eqref{eq:cone-condition} before passing to the limit $\kappa\to\infty$, we obtain by H\"older's inequality and weak averaging of $\cos^2$
\[
 0\ge\langle-\B(q,q),v\rangle=\int_\Omega q^\top\nabla v\,q\,dx
 \longrightarrow \tfrac12\int_U\chi^\top\nabla v\,\chi\,dx .
\]
We may use $\chi=\phi a$ with $\phi\in\cc(U)$ and $a\perp\xi_i$, since multiplication by the cosine does not increase the $L^4$ approximation error. Hence $a^\top\nabla v\,a\le0$ a.e.\ on $U$ by localization. Each of the finitely many vectors $\xi_j$ and $\xi_j\pm\xi_k$ is perpendicular to at least one axis. On a common set of full measure the diagonal entries in this basis are nonpositive and sum to zero. They vanish, and the two signs then force every off-diagonal entry of the symmetric gradient to vanish. Thus $v|_U$ is a rigid field $r$ with $r_3\in\operatorname{span}\{1,x_1,x_2\}$. To apply~\eqref{eq:joint-ranks}, we show that the affine extension of $r$ is tangent to $\Sigma$.
For $B_0\Subset U$ and $\phi\in\cc(B_0)$ with $\int_{B_0}(1,x_1,x_2)\phi\,dx=0$, we have $\pm q\in\mathcal K_V$ by bipolarity, where $q=P(e_3\phi)$. Here $\curl q=\curl(e_3\phi)$ is supported in $B_0$, where $v=r$. Apply~\eqref{eq:cone-condition} and Lamb's identity $(q\cdot\nabla)q=(\curl q)\times q+\tfrac12\nabla|q|^2$. Integrating by parts on $\Omega$ with $\Div r=0$ and $\nabla r+(\nabla r)^\top=0$, we obtain as in~\cite[(8.4)]{hlz}
\begin{equation}\label{eq:boundary-test}
 0\ge(v,-PN(q,q))=-(r,(\curl q)\times q)=\tfrac12\int_\Sigma(r\cdot n)|\Tr q|^2\,dS .
\end{equation}
To apply~\eqref{eq:boundary-test} we shall combine four localized traces to cancel the three moments. For $f\in\cc(\R^3)$ put $\mathcal T f=\Tr P(e_3 f)$. We show that the $L^2(\Sigma)^3$ closure of $\mathcal T(\cc(B_0))$ contains a nonzero smooth field supported in any prescribed nonempty open patch of $\Sigma$.

For $p\in\cc(\R^3)$ set
\[
 W(p)=e_3\Delta p-\nabla\partial_3p=-\curl(\nabla p\times e_3).
\]
We first show by duality that this closure contains $\nabla_\Sigma\partial_3p$ whenever $W(p)$ is tangent to $\Sigma$.
Let $\ell\in (L^2(\Sigma)^3)^*$ annihilate $\mathcal T(\cc(B_0))$. By Neumann regularity $\Lambda(f)=\ell(\mathcal T f)$ defines a distribution on $\R^3$.
For such $p$, $W(p)$ equals $P(e_3\Delta p)$ since it is solenoidal. In particular $\Lambda(\Delta p)=0$ for $p\in\cc(\Omega)$. As in~\cite[proof of Lemma~19]{hlz}, harmonicity and vanishing on $B_0$ imply that $\Lambda$ vanishes in $\Omega$. Thus $\supp\Lambda\subset\Sigma$.

Take $\rho$ smooth and equal to signed distance near $\Sigma$, with $n=\nabla\rho$ there. For $m$ greater than the order of the compactly supported distribution $\Lambda$, we have $\rho^m\Lambda=0$ since $\rho^m$ vanishes to order $m$ on $\Sigma$. Set $p=\rho^{j+2}f$ for $j\ge0$. By the product rule, for some smooth $F$,
\[
 \Delta p=(j+1)(j+2)\rho^jf+\rho^{j+1}F\quad\text{near }\Sigma,\qquad
 \Tr W(p)=(j+1)(j+2)\big[\rho^jf(e_3-n_3n)\big]|_\Sigma .
\]
Hence $\Lambda(\Delta p)=\ell(\Tr W(p))$. For $j\ge1$ the trace vanishes, so $\rho^{j+1}\Lambda=0$ implies $\rho^j\Lambda=0$. Descending to $j=1$ and then taking $j=0$ yields $\Lambda(f)=\ell((e_3-n_3n)f|_\Sigma)$. For any $p$ with $W(p)$ tangent, this identity applied to $\Delta p$ gives
\[
 \ell(\nabla_\Sigma\partial_3p)=\Lambda(\Delta p)-\ell(\Tr W(p))=0 .
\]
We now make this gradient nonzero in the prescribed patch. By Stokes' theorem $W(p)$ is tangent if the tangential part of $\nabla p\times e_3$ equals $\nabla_\Sigma b$. We use smooth tests compactly supported in a neighborhood meeting $\Sigma$ only in the patch, extended by zero.

If $n=\pm e_3$ throughout the patch, take $p=\rho z$, where $z$ is a smooth test function equal to $x_1-y_1$ near a point $y$ of the patch. Then $b=0$ works and $\partial_3p=\pm z$ near $y$ on $\Sigma$. Otherwise restrict to a neighborhood where $h=|n'|^2>0$, with $n'=n-n_3e_3$. Introduce the tangential derivatives
\[
 R=(n\times e_3)\cdot\nabla,\qquad D_1=\partial_3-(n_3/h)n'\cdot\nabla,\qquad D_2=(n_3/h)R .
\]
For local tests $a,b$ satisfying $D_1b=D_2a$ on $\Sigma$, set
\[
 p=a+\rho(Rb-n'\cdot\nabla a)/h,\qquad \partial_3p|_\Sigma=D_1a+D_2b .
\]
On $\Sigma$ the scalar products of $\nabla p\times e_3$ with the tangent vectors defining $R,D_1$ are $n'\cdot\nabla p=Rb$ and $D_2a=D_1b$, respectively.

For each $y$ chosen below, let $z$ be a test supported in the corresponding neighborhood with $z=x_3-y_3$ near $y$. If $n_3\equiv0$, choose any $y$ in the patch and take $a=z^2$, $b=0$. Then $D_2=0$ on the patch and $D_1\partial_3p(y)=2$.

Otherwise restrict to a smaller patch where $n_3\ne0$. The commutator $[D_1,D_2]$ is tangent and annihilates $x_3$, so it is a smooth multiple $\alpha D_2$ of the nonzero horizontal field $D_2$. With $k=D_2\alpha$ we have
\[
 a=D_1f+\alpha f,\quad b=D_2f+\psi \quad\Longrightarrow\quad D_1b-D_2a=D_1\psi-kf .
\]
If $k\equiv0$, take any $y$ and put $\theta=D_1z$, $\psi=0$. Otherwise choose $y$ with $k(y)\ne0$ and set
\[
 \theta=4kD_1z+2zD_1k,\qquad \psi=z^4k^2 .
\]
With $f=z^3\theta$ we have $D_1\psi=kf$ and $\theta(y)\ne0$. Since $z(y)=0$, $D_1z(y)=1$ and $D_2z(y)=0$, the product rule gives $D_1(D_1a+D_2b)(y)=D_1^3f(y)=6\theta(y)\ne0$. This proves the claim.

Suppose $g=r\cdot n>0$ on a patch. Fix four such fields $w_i$ on disjoint subpatches and approximate each within $\eps$ in $L^2(\Sigma)$ by $\mathcal T\phi_i$, $\phi_i\in\cc(B_0)$. Since the four moment vectors in $\R^3$ are dependent, choose $a_i$ with $\max_i|a_i|=1$ so that $\phi=\sum_i a_i\phi_i$ has zero moments. Then $w=\sum_i a_iw_i$ satisfies $\|\mathcal T\phi-w\|_{L^2(\Sigma)}\le4\eps$. By disjointness and since $w=0$ where $g<0$,
\[
 0<\min_i\int_\Sigma g|w_i|^2\,dS\le\int_\Sigma g|w|^2\,dS
 \le 2\int_\Sigma g|\mathcal T\phi|^2\,dS+2\|g\|_{L^\infty(\Sigma)}(4\eps)^2 .
\]
This contradicts~\eqref{eq:boundary-test} for small $\eps$. Since $g\le0$ and the flux is zero, $r\in\mathfrak r$. As $v=r$ on $U$, $\supp b_i\subset\overline U$ and $\pm b_i\in\mathcal K_V$, we have $B^*r=B^*v=0$. By~\eqref{eq:joint-ranks}, $r=0$. Hence $(Pf,v)=0$ for $f\in\cc(B_0)^3$, and $\pm Pf\in\mathcal K_V\cap H$ by bipolarity. By the closure argument after~\eqref{eq:recovery}, both signs in~\eqref{allforces} are generators and hence satisfy~\eqref{eq:replacement}.
\end{proof}
\section{Separation of free histories}\label{finish}
Proposition~\ref{prop:spectral} proves $m,p\ge d$. For the converse, we choose $b_1,\dots,b_d$ as in Proposition~\ref{prop:actuators}.

\begin{proof}[Proof of Theorem~\ref{sharp}]
We construct one flat $\Psi$ for all radii. Write $X,Z$ for the restrictions to $\omega_o$ of two free solutions on $[0,T]$. Fix a countable dense subset of the unit sphere of $(L^2(\omega_o)^3)^*$. For $\ell$ in this set, $a\in\mathbb Q\setminus\{0\}$ and $\sigma>0$, consider crossings
\begin{equation}\label{eq:crossing}
 0<t<T,\qquad \ell X(t)=a\ne0,\qquad \min\{|\ell X'(t)|,|\ell Z(t)-a|\}>\sigma>0 .
\end{equation}
For each $n\ge0$ choose $0<t_n<T_n\le d_n=1/(n+1)$ so that all free solutions with $\Vn{u_0}\le n+1$ exist on $[0,T_n]$. In the Fr\'echet space $C_b^\infty(L^2(\omega_o)^3)$ take the closed span of $\psi(\ell v)$ with $\ell$ in the fixed set and $\psi\in\cc(\R\setminus\{0\})$. For each $n,\ell$ and rational $a\ne0$ consider all pairs from this ball satisfying $\ell X(t_n)=a$ and $\min(|\ell X'(t_n)|,|\ell Z(t_n)-a|)\ge d_n$. Require uniformly over these pairs at $t=t_n$
\begin{equation}\label{eq:dominance}
 \exists\, k\ge1,\quad \exists\,b>0,\qquad |(Y_1\circ X-Y_1\circ Z)^{(k)}(t)|\ge b .
\end{equation}
By smoothing at $t_n$ all derivatives up to order $k$ of the restrictions are uniformly bounded. By the chain rule, variations in~\eqref{eq:dominance} are bounded by $C_{n,k}\|\Psi_1-\Psi_2\|_{C_b^k}$. Hence this condition is open. For density in a $C_b^m$ neighborhood, set $k=m+1$ and $F(v)=\alpha^{k-1/2}\varphi((\ell v-a)/\alpha)$ with $\varphi\in\cc(-1,1)$ equal to $s^k/k!$ near zero. Then
\[
\begin{gathered}
 0<\alpha<\min\{|a|,d_n\}\implies F=0\text{ near }0,Z(t),\quad \|F\|_{C_b^{k-1}}=O(\sqrt\alpha),\\
 |(F\circ X)^{(k)}(t)|\ge \alpha^{-1/2}d_n^k .
\end{gathered}
\]
The unperturbed difference is uniformly bounded, so one small $\alpha$ suffices for $b=1$. By Baire's theorem the intersection over $(n,\ell,a)$ meets the ball $\|\Psi\|_{C_b^r}<\delta$. Every member of the closed span is flat at zero and globally Lipschitz by boundedness of its first derivative.

For $0<A<B<T$ and a common $V$ bound $M$ on $[0,T]$, choose $n\ge M$ with $t_n<A$, $T_n<T-B$, $d_n<\sigma$. For any crossing satisfying~\eqref{eq:crossing} with $t\in(A,B)$, restart both solutions at $t-t_n$ for time $T_n$. Time translation preserves derivatives. Thus, for fixed $\ell,a,\sigma$, the same $k,b$ work for all such pairs and all crossings in $(A,B)$.

Suppose $Y_1\circ X=Y_1\circ Z$ on an interior interval. If $X,Z$ differ, they differ throughout a smaller interval. If either restriction is constant in time there, unique continuation applied to small time shifts implies that the corresponding solution is stationary on that interval and hence zero by the energy identity. Thus at least one restriction, say $X$, varies in time. Choose a point with $X'\ne0$, shifting it slightly if needed so that $X\ne0$ as well. Our dense set contains a test $\ell$ nonzero on $X,X',X-Z$ since only three hyperplanes are excluded. By local strict monotonicity $\ell X$ crosses a nonzero rational level nearby. With $A=t/2$, $B=(t+T)/2$ and $M$ the larger supremum norm in $V$,~\eqref{eq:dominance} contradicts equality of all derivatives there. Thus $X=Z$ on the interval. By~\eqref{eq:lin-div}, unique continuation and forward uniqueness the velocities agree there and thereafter.

By flatness $DY(0)=\mathcal C$, so Proposition~\ref{prop:spectral} applies. The integrals $p_{\chi,1}$ determine $Y_1$ on $I_R$ and hence the endpoint of the free trajectory. Take the auxiliary force in~\eqref{eq:preliminary} from Proposition~\ref{prop:gluing}.

Write each $\beta_i$ as a difference of squares supported away from $\mathbf p=0$. On $\mathcal G=\{(x(h),\mathbf p(h)):h\in\mathcal H\}$ apply Proposition~\ref{prop:simulation} successively to $\pm P\widetilde b_i$, including all other terms in the background force $a$. Choose the terminal errors in $V$ to sum to less than $\delta_0/8$. Adding the errors from sampling and smooth approximation in the proof of Proposition~\ref{prop:gluing} bounds the total error in $V$ by $\delta_0/2+\delta_0/8+\delta_0/8<\delta_0$. The resulting smooth control coefficients $\gamma(t,\mathbf p)$ vanish near $\mathbf p=0$. By Lemma~\ref{lem:selection} with tolerance $\eta/4$, the force $B\gamma(t-t_R,\mathbf p(t))$ yields
\[
 \sup_{h\in\mathcal H}\|u(t_R+\tau)\|_4\le\eta/4+\|V\hookrightarrow L^4\|\,\delta_0<\eta/2 .
\]
Now~\eqref{eq:free-terminal} and Proposition~\ref{prop:gluing} give~\eqref{decay} for every $R$ with the same actuators and outputs.
\end{proof}

\section*{Acknowledgments}
The authors used OpenAI's ChatGPT and Codex to help search the literature,
develop and check proofs, and draft and revise the manuscript.
They take full responsibility for its content.

The Lean 4 proofs and verification scripts are available at\\
\mbox{\url{https://github.com/liuzhaobo-site/ns-semiglobal-lean}}
(\href{https://github.com/liuzhaobo-site/ns-semiglobal-lean/tree/2c03560a0a9fde759c9e17e986cce1677d865eab}{commit \texttt{2c03560}}).

\end{document}